\documentclass[11pt,a4paper]{article}
\usepackage[T1]{fontenc}
\usepackage[a4paper,hmargin=30mm,top=25mm,bottom=26mm]{geometry}
\usepackage{amsmath,amssymb,amsthm,mathtools}
\usepackage{newpxtext,newpxmath}
\usepackage{microtype}
\usepackage{tikz}
\usetikzlibrary{arrows.meta}
\usepackage[font=small,labelfont=bf]{caption}
\usepackage[hidelinks,pdfauthor={Zhuoqi Li, Jianyu Mao, Linfeng Zhou},pdftitle={A Landsberg metric on the two-torus that is not Berwald}]{hyperref}
\newtheorem{theorem}{Theorem}
\newtheorem{lemma}[theorem]{Lemma}

\newcommand{\Torus}{\mathbb{T}}
\allowdisplaybreaks[1]
\title{A Landsberg metric on the two-torus\\ that is not Berwald}
\author{Zhuoqi Li \and Jianyu Mao \and Linfeng Zhou}
\date{}
\begin{document}
\maketitle
\begin{abstract}
We construct a smooth, strongly convex, nonreversible Landsberg metric
on the closed two-torus whose Berwald tensor is nonzero. A periodic
oscillator and its amplitude derivative determine the cotangent
indicatrices. Abel inversion and a tame inverse theorem give an exact
common period on an interval of positive amplitudes. We compute the
Berwald tensor from the canonical spray on the full slit tangent bundle.
\end{abstract}
\section{The cotangent ovals}

At each point $x=(x^1,x^2)$ of the torus, we seek a smooth, strongly
convex oval $\Sigma_x^*$ enclosing the origin in $T_x^*\Torus^2$.
The oval assigns to a tangent vector $y=(y^1,y^2)$ the length
$F(x,y)=\max_{\ell\in\Sigma_x^*}\ell(y)$. To see the construction
in its simplest form, take a positive amplitude $a$ and the ellipse
\[
 \ell=(\sin s,a\cos s),\qquad
 u=(\sin s,a^{-1}\cos s),\qquad \ell(u)=1,\quad \ell_s(u)=0 .
\]
The covector $\ell(s)$ attains its maximum on the tangent unit oval
at $u(s)$. On the torus, a positive
$2\pi$-periodic choice $a=a(x^1)$ gives the Riemannian metric
$(dx^1)^2+a(x^1)^2(dx^2)^2$. The first base circle varies the ellipse,
the second acts by translations, and $s$ runs around a single fibre.
We deform these ellipses to obtain the following result.

\begin{theorem}\label{thm:main}
The closed two-torus admits a Finsler metric, smooth and strongly convex
on its entire slit tangent bundle, whose Landsberg tensor $L$ vanishes identically and whose Berwald tensor $B$ is nonzero somewhere.
Each of its tangent norms is nonreversible.
\end{theorem}

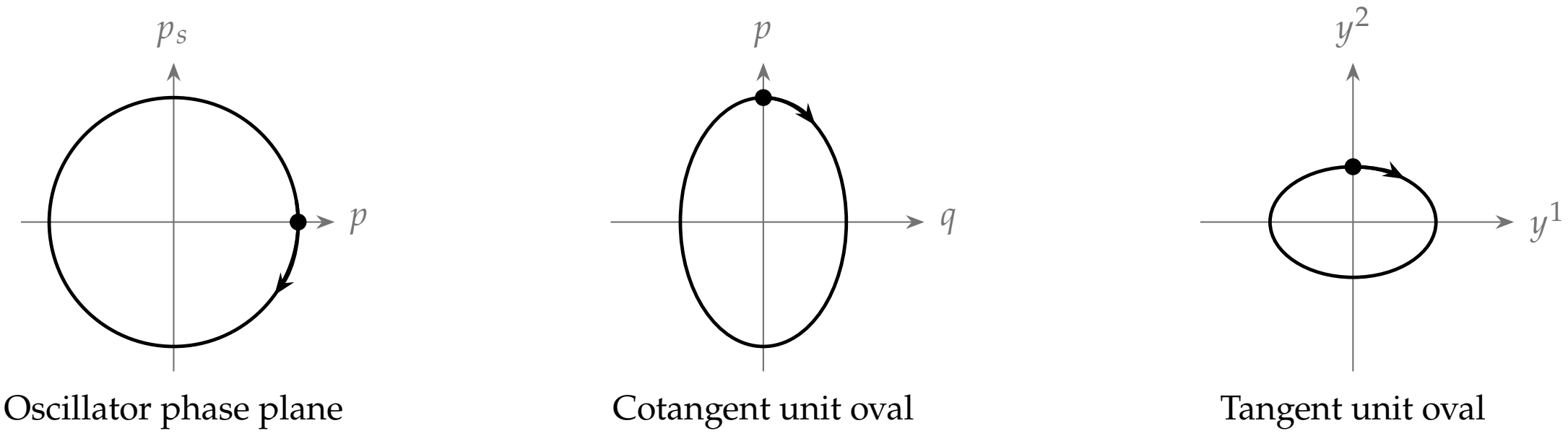
\begin{figure}[htbp]
\centering
\begin{tikzpicture}[x=.76cm,y=.76cm,>=Stealth,font=\footnotesize,
 axis/.style={->,thin,black!55},oval/.style={line width=.9pt},
 travel/.style={-{Stealth[length=2mm]},line width=.95pt}]
\begin{scope}
 \draw[axis] (-1.84,0)--(1.94,0) node[right] {$p$};
 \draw[axis] (0,-1.80)--(0,1.92) node[above] {$p_s$};
 \draw[oval] (0,0) circle[radius=1.5];
 \draw[travel] (10:1.5) arc[start angle=10,end angle=-36,radius=1.5];
 \fill (1.5,0) circle[radius=2.2pt];
 \node[below] at (0,-1.90) {Oscillator phase plane};
\end{scope}
\begin{scope}[xshift=5.4cm]
 \draw[axis] (-1.84,0)--(1.94,0) node[right] {$q$};
 \draw[axis] (0,-1.80)--(0,1.92) node[above] {$p$};
 \draw[oval] (0,0) ellipse[x radius=1,y radius=1.5];
 \draw[travel] (0,1.5) arc[start angle=90,end angle=51,x radius=1,y radius=1.5];
 \fill (0,1.5) circle[radius=2.2pt];
 \node[below] at (0,-1.90) {Cotangent unit oval};
\end{scope}
\begin{scope}[xshift=10.8cm]
 \draw[axis] (-1.84,0)--(1.94,0) node[right] {$y^1$};
 \draw[axis] (0,-1.80)--(0,1.92) node[above] {$y^2$};
 \draw[oval] (0,0) ellipse[x radius=1,y radius=.66667];
 \draw[travel] (0,.66667) arc[start angle=90,end angle=51,x radius=1,y radius=.66667];
 \fill (0,.66667) circle[radius=2.2pt];
 \node[below] at (0,-1.90) {Tangent unit oval};
\end{scope}
\end{tikzpicture}
\caption{Harmonic motion with $a=3/2$. From left to right: $(p,p_s)$,
$\ell$ and $u$, drawn to the same scale. The dots mark $s=0$.}\label{fig:ovals}
\end{figure}

\subsection{From the ellipse to an oscillator}
In Figure~\ref{fig:ovals} the circle on the left records the oscillator
state $(p,p_s)$. The middle curve is the covector oval that defines the
norm, and the right-hand curve consists of its unit tangent vectors.
The same parameter $s$ marks corresponding points on all three curves.

For the ellipse, $p=a\cos s$ solves $p_{ss}+p=0$, and
$-\partial_s\partial_a p=\sin s$ gives the first covector coordinate.
For a general tangent unit oval $u=u(s)$, use the energy $E$ and its
fibre Hessian $g$ to choose angular arclength, so that $g_u(u_s,u_s)=1$.
Write
\[
 E=\tfrac12 F^2,\quad g_y=D_y^2E,\quad
 \ell=D_y E|_u,\quad m=\ell_s,\quad w=u_s .
\]
Homogeneity gives $\ell(u)=1$, and tangency gives $\ell(w)=0$.
Since $m=g_u(w,\cdot)$, we also have $m(u)=0$ and $m(w)=1$.
Thus $(\ell,m)$ is dual to $(u,w)$. Differentiation now gives
$m_s(u)=-1$, so $m_s=-\ell+Im$ for some scalar $I$. Differentiating
the duality relations gives $w_s=-u-Iw$. In the identity
$\partial_s[g_u(w,w)]=0$, this yields $I=\tfrac12(D_yg)_u[w](w,w)$,
the Cartan scalar in this orientation.

On a Landsberg surface $I$ is constant along unit geodesics
\cite[\S1]{Mao2026}. Translation in $x^2$ supplies another conserved
quantity, the momentum $p=\ell(\partial_{x^2})$. This suggests choosing
$I=-f(p)$. Evaluating $\ell_{ss}=-\ell+I\ell_s$ on
$\partial_{x^2}$ then gives the fibre equation
\[
 p_{ss}+f(p)p_s+p=0,\qquad p(a,0)=a,\quad p_s(a,0)=0 .
\]
Here $s$ measures travel around one fibre oval. For small odd $f$
each phase orbit in the chosen amplitude range closes by reflection. The other covector coordinate
acquires a shear $-T'(a)p$ after one period (Section~\ref{sec:geometry}).
Lemma~\ref{lem:plateau} prescribes $T$ on a positive amplitude interval
while keeping $f'(0)\ne0$. Every orbit in that interval still crosses
$p=0$, where this derivative will detect the Berwald tensor.

\subsection{Relation to earlier work}
Mao \cite[Theorems~1.1 and~8.1]{Mao2026} constructs a zero-flag-curvature
Landsberg metric on a plane domain. A time-periodic control makes the
time-$2\pi$ map of a forced oscillator the identity on an open set of
initial states $z$, and $d_z h(s,z)$ gives the closed covector oval.
Ming Li and Kefeng Liu \cite[Theorems~2.1 and~11.1, Corollary~1.2]{LiLiu2026}
use the inverse variational flow for the tangent oval and balanced seeds
to obtain countably many pairwise locally nonhomothetic examples on
plane domains.

The variational frame also appears here. We follow
Mao's notation $(u,w)$ and $(\ell,m)$ and his spray convention. In our
autonomous equation the unknown is the damping profile $f$, chosen to
prescribe the common period. A periodic choice of amplitude closes the base.
Project draft~V, \S8, records this periodic sampling. Draft~VI, \S9,
reconstructs the missing covector coordinate from the amplitude
derivative, assuming a common period \cite{ProjectNotes}.
Lemma~\ref{lem:plateau} supplies that period.

Sabau, Shibuya and Shimada give a criterion for a generalized Finsler
coframing to define a classical surface. It requires, in particular,
that each indicatrix embed in its tangent plane
\cite[Theorem~2.1]{SabauEtAl2012}. We verify this embedding by following
the direction of the covector oval through a full turn. Mu, Miao and
Huang use isochronous centres in a rotationally symmetric construction
of flat Finsler metrics \cite{MuMiaoHuang}. Here the common period is
prescribed on an interval separated from the centre.
Dazord's rigidity theorem for Landsberg two-tori without conjugate
points \cite{Dazord1971} implies that the metric of
Theorem~\ref{thm:main} has conjugate points.

\section{Closing the ovals over the torus}\label{sec:geometry}

\subsection{The closed dual frame}
Let $p(a,s)$ solve the oscillator with $p(a,0)=a$, $p_s(a,0)=0$.
Assume a common primitive period $T$ on $J\subset(0,\infty)$, one
monotone arc in each direction between $a$ and $-a$, and smooth odd
$f$ with $f'(0)\ne0$. Amplitude derivatives keep $s$ fixed. For the
covector $\ell=(q,p)$, the missing coordinate $q$ must also fit the
base variation $a=a(x^1)$. In the unit energy form $q\,dx^1+p\,dx^2$,
the coefficient of $dx^1\wedge dx^2$ in its exterior derivative is
$a'p_a$. In $(ds-a'\,dx^2)\wedge(q_s\,dx^1+p_s\,dx^2)$ the same
coefficient is $a'q_s$. Thus $q_s=p_a$ gives the first structure
equation in \eqref{eq:torus-coframe}, including at critical points of
$a$. Requiring $q_{ss}=-q+Iq_s$, the same angular equation as for $p$,
now determines $q$.
\[
 I=-f(p),\qquad \xi=p_a,\qquad q=-\xi_s+I\xi,\qquad m=\ell_s .
\]
Indeed $\xi_{ss}=-\xi+I\xi_s+I_s\xi$ since $I_a p_s=I_s\xi$. Hence
\begin{equation}\label{eq:oval-ode}
 q_s=\xi,\qquad m_s=-\ell+Im .
\end{equation}
With a variable return time $T(a)$, differentiating
$p(a,s+T(a))=p(a,s)$ in $a$, and then in $s$, would give
\[
 \xi(s+T)=\xi(s)-T'p_s(s),\qquad q(s+T)=q(s)-T'p(s),
\]
where the second identity uses $p_{ss}-Ip_s=-p$. At the initial turn
the displacement of $q$ is $-aT'$. A common period removes the shear, so
$\ell$ and $m$ descend to $J\times(\mathbb R/T\mathbb Z)$.

We use Mao's frame notation \cite[\S8]{Mao2026}. With the covector
components ordered as $(q,p)$, the angular orientation is clockwise, so our signed
determinant $\Delta=\det(\ell,m)$ has the opposite sign to the positive
$D$ of that reference. In fact
\[
 \Delta_s=I\Delta,\qquad \Delta(a,0)=-a,\qquad
 \det(m,m_s)=\Delta .
\]
The polar angle of $\ell$ decreases strictly. It crosses the positive
$q$-axis just once. Indeed at either zero of $p$ one has $q=\Delta/p_s$.
Thus its direction map is a circle diffeomorphism. The angle from
$\ell$ to $m$ lies in $(-\pi,0)$, so $m$ has the same winding.
Its direction map is also a diffeomorphism since $\det(m,m_s)<0$.

\subsection{The norm and its base periods}
Define $u$ by $\ell(u)=1$, $m(u)=0$, and set $w=u_s$. Differentiating
the duality relations with \eqref{eq:oval-ode} yields
\begin{equation}\label{eq:primal-frame}
 \ell(w)=0,\qquad m(w)=1,\qquad w_s=-u-Iw .
\end{equation}
The direction of $u=(p_s,-q_s)/\Delta$ is a fixed quarter-turn from
that of $m$. Every $y\ne0$ therefore has a unique representation
$y=\rho u(a,s)$, $\rho>0$, $s\bmod T$. Its inverse is smooth jointly
in $(a,y)$ by the inverse function theorem, since $u,\rho w$ are
independent. Define $F_a(\rho u)=\rho$, $F_a(0)=0$. Compactness of
the angular circle gives continuity at zero, uniformly for $a$ in a
compact subinterval of $J$. With $E=F_a^2/2$, fibre differentiation
gives
\[
 d_y\rho=\ell,\qquad d_ys=m/\rho,\qquad d_yE=\rho\ell,
 \qquad g_y=\ell\otimes\ell+m\otimes m .
\]
Thus $(u,w)$ is orthonormal in every nonzero direction, including at
both turns. The maximum of $s\mapsto\ell(s)(u(s_0))$ is $1$. It has
exactly two critical points by the tangent-direction diffeomorphism,
and its second derivative at $s_0$ is $-1$. Hence $\ell$ is the
unit coindicatrix and $s$ is angular arclength. Differentiating $g_u$
in $s$ gives $2I\,m\otimes m$, fixing the Cartan scalar sign.

In the translation frame on $\mathbb R^2/(2\pi\mathbb Z)^2$ take
$F(x,y)=F_{a(x^1)}(y)$ with smooth nonconstant $2\pi$-periodic $a$
whose image is compactly contained in $J$.

The deck translations $x^1\mapsto x^1+2\pi$ and $x^2\mapsto x^2+2\pi$
preserve $a$ and the coordinate frame. Both
identify covectors at the same value of $s\bmod T$. Thus the descent
works for every ratio $T/(2\pi)$.
At a critical point of $a$ the unit energy form is still
$q\,dx^1+p\,dx^2$, since the chosen frame is regular there.
If $G_0$ denotes the spray coefficients of the strip metric in the
coordinates $(a,x^2)$, sampling with the same velocity components gives
$G^i(x,y)=a'(x^1)G_0^i(a(x^1),x^2,y)$. Each nonzero base derivative in the energy formula for $G$
acquires the factor $a'$.

\subsection{Spray and curvature}
On the unit bundle use $\omega_1=m_i\,dx^i$, $\omega_2=\ell_i\,dx^i$,
$\omega_3=ds-a'\,dx^2$. Since $p_a=q_s$, $p_{sa}=q_{ss}$, one obtains
\begin{equation}\label{eq:torus-coframe}
 \begin{aligned}
 d\omega_2&=\omega_3\wedge\omega_1,&
 d\omega_1&=\omega_3\wedge(-\omega_2+I\omega_1),&
 d\omega_3&=(a''/\Delta)\,\omega_1\wedge\omega_2 .
 \end{aligned}
\end{equation}
Put $T_1=\partial_{x^1}$, $T_2=\partial_{x^2}+a'\partial_s$ at fixed $\rho$.
Both commute with $\partial_s$, and $[T_1,T_2]=a''\partial_s$ is vertical.
The connection form is determined by the first two equations. Any
difference is a multiple of $\omega_1$ by the first displayed identity,
and the second forces this multiple to vanish. In the convention of
\cite[(8.14)]{Mao2026}, the last identity therefore gives flag curvature
$K=a''/\Delta$ and Landsberg scalar zero. For the tensor calculation,
evaluate the first two exterior derivatives on $(T_1,T_2)$ to get
$T_i\ell_j=T_j\ell_i$ and $T_i m_j=T_j m_i$.

Write $t$ for geodesic time and take the spray convention
$\ddot x^i+2G^i(x,\dot x)=0$. Consider the evolution with derivative
$\rho u^iT_i$ at fixed $\rho$. Its base velocity is $y$. Differentiating $y=\rho u$ in $x^j$ at fixed
$y$, and pairing with $\ell$, gives the Euler--Lagrange identity
\[
 \left. E_{x^j}\right|_y=-\rho^2\ell(\partial_j u)
 =\rho^2(T_j\ell)(u)=\rho^2u^i T_i\ell_j
 =\frac{d}{dt}(\rho\ell_j).
\]
Here $\partial_j u$ fixes $s$, and $m(u)=0$. Strong convexity makes
the Euler--Lagrange acceleration unique, whence
\begin{equation}\label{eq:torus-spray}
 2G=-\rho^2u^i T_i u .
\end{equation}
For $\lambda=\ell,m$, differentiating the constant pairings with
$u,w$ and using $T_i\lambda_j=T_j\lambda_i$ gives
\[
 \lambda(u^i T_i w-w^iT_i u)
 =-(u^iw^j-w^iu^j)T_i\lambda_j=0.
\]
Thus $\partial_s(u^iT_i u)=2w^iT_i u$. Using $d_y\rho=\ell$,
$d_ys=m/\rho$ and $u^i\ell_j+w^i m_j=\delta^i_j$ now yields
\begin{equation}\label{eq:torus-nonlinear}
 N_j:=\partial_{y^j}G=-\rho T_j u,\qquad
 D_yN_j=-(T_j u)\otimes\ell-(T_j w)\otimes m .
\end{equation}
The actual horizontal lifts at fixed $\rho$ are thus $T_1,T_2$.
In physical velocity coordinates along $T_j$, $y$ changes by
$\rho T_j u=-N_j$. Consequently $s$ changes by $2\pi a'$ modulo $T$
under parallel transport round the second base circle. This records
the holonomy of the metric after it has descended to the torus.

Since $D_yN_j$ is zero-homogeneous, only its angular derivative enters $B$.
The frame equations and $[\partial_s,T_j]=0$ give
\[
\begin{aligned}
 \partial_s(D_yN_j)
 &=-T_j w\otimes\ell-T_j u\otimes m
   +T_j(u+Iw)\otimes m-T_j w\otimes(-\ell+Im)\\
 &=(T_j I)\,w\otimes m .
\end{aligned}
\]
Since $T_1p=a'p_a=a'm_1$ and $T_2p=a'p_s=a'm_2$,
$T_j I=-a'f'(p)m_j$. The full tensor, in the convention
$B^i{}_{jkl}=\partial_{y^j}\partial_{y^k}\partial_{y^l}G^i$, is
\begin{equation}\label{eq:torus-berwald}
 B^i{}_{jkl}(x,\rho u)=-\frac{a'f'(p)}{\rho}\,w^i m_jm_km_l .
\end{equation}
Mao's formula \cite[(8.5)]{Mao2026} has the same tensor factors, with coefficient $\Phi_{vv}/\rho$ for the forced oscillator. As $d_y E=\rho\ell$ and $\ell(w)=0$, contraction gives
\[
 L_{jkl}=-\tfrac12 E_{y^i}B^i{}_{jkl}
   =\tfrac12 a'f'(p)\,\ell(w)\,m_jm_km_l=0 .
\]
At any $x$ with $a'\ne0$ choose a crossing $p=0$. Taking $\rho=1$
and using $m(w)=1$ gives $B_{(x,u)}(w,w,w)=-a'f'(0)w\ne0$.

Reversibility in one fibre would make its antipodal map an
orientation-preserving, fixed-point-free isometric involution of its
arclength circle. It must shift $s$ by $T/2$. Evenness of $E$ makes
$d_yE$ odd, hence $p(s+T/2)=-p(s)$. Substitution in the oscillator at
both phases gives $2f(p)p_s=0$ by oddness of $f$. A transverse
crossing would then force $f$ to vanish near zero, contradicting
$f'(0)\ne0$.

\section{A smooth interval of constant period}\label{sec:plateau}

\begin{lemma}\label{lem:plateau}
There exist a smooth odd \(f\) with \(f'(0)\ne0\), a nonempty open interval
\(J\Subset(0,\infty)\), and \(T_*>2\pi\) such that the solution of
\begin{equation}\label{eq:oscillator}
 p_{ss}+f(p)p_s+p=0,\qquad p(0)=c,\quad p_s(0)=0
\end{equation}
has primitive period \(T_*\) for every \(c\in J\). It decreases strictly
from \(c\) to \(-c\) and increases strictly back to \(c\).
On the sampled momentum interval \(f\) can be arbitrarily small
in any prescribed finite number of smooth norms.
\end{lemma}

\noindent\textit{Proof of Lemma~\ref{lem:plateau}.}
Reflection first gives a return for each amplitude. To control the
elapsed time, we solve an Abel integral equation for the leading
period excess near the harmonic oscillator. We then compute the
differential of the exact period map and invert it at each nearby
profile. This last step makes the common period exact.

\subsection{Return and period excess}

Take \(0<c\le C\), \(|f|\le1\) on \([-C,C]\), and write \(v=p_s\).
Uniqueness excludes \((p,v)=(0,0)\). At a turn with \(p>0\),
\(v_s=-p<0\), so \(v<0\) from the initial turn to the first zero of \(p\).
In particular the momentum stays in the interval on which the damping
bound is available.
This crossing occurs in finite time since
\[
 |v_s|\le c+|v|,\qquad (\arg(p+iv))_s
 =-1-\frac{f(p)pv}{p^2+v^2}\le-\tfrac12.
\]
At its time \(\tau_+\), oddness and uniqueness give
\(p(\tau_++s)=-p(\tau_+-s)\). Reflection thus takes the orbit to
\((-c,0)\). The same argument from this turn gives an ascending crossing
after time \(\tau_-\) and a return to \((c,0)\).
Both crossings are transverse by uniqueness. Their times are smooth in
amplitude on compact subintervals of \((0,C]\), by the implicit
function theorem for the flow. Strict monotonicity
between turns makes \(T(c)=2(\tau_++\tau_-)\) primitive.

To measure the excess over the harmonic period $2\pi$, we use
Chouikha's change of velocity \cite[\S3.5, Lemma~2]{Chouikha2005}.
Chouikha relates this change in the normalized equation to Sabatini's
transformation \cite[Lemma~2]{Sabatini1999}. Set
\[
 A(p)=\int_0^p u f(u)\,du,\qquad
 \mu(p)=A(p)/p^2=\int_0^1 r f(rp)\,dr,\qquad z=v+p\mu(p).
\]
Then \(p\mu'+2\mu=f\), \(p_s=z-p\mu\) and \(z_s=-p-\mu p_s\).
The curve \((p,z)\) crosses the positive \(z\)-axis once clockwise, so
\begin{equation}\label{eq:polar}
 (\arg(p+iz))_s=-1+\frac{p^2\mu^2}{p^2+z^2},\qquad
 T(c)-2\pi=\int_0^{T(c)}\frac{A(p)^2/p^2}{p^2+z^2}\,ds .
\end{equation}
At small amplitude \(p/c\to\cos s\) in \(C^1\) on bounded time intervals
by rescaling \eqref{eq:oscillator}. Transversality gives \(T(c)\to2\pi\).
Since \(A(p)=f'(0)p^3/3+O(p^5)\), integration of \(\cos^4s\) yields
\(T(c)=2\pi+\pi f'(0)^2c^2/12+o(c^2)\).
Thus our interval must be separated from zero
(cf.\ \cite[Corollary~4]{Chouikha2005}).

\subsection{Abel calibration}

Choose \(W\) smooth and even, positive off zero and equal to \(p^4\)
near zero. Set \(A_0=p\sqrt W\), \(f_0=A_0'/p\) and \(f=\varepsilon f_0\),
so \(f_0\) is smooth odd and \(f_0'(0)=3\). Put $X=c^2$, $U=p^2$, $V(U)=W(\sqrt U)/\sqrt U$. Define
\[
 P(\varepsilon,V)(X)=\frac{X}{2}\int_0^{T(c)}
        \frac{W(p)}{p^2+z^2}\,ds
 =\frac{X}{2\varepsilon^2}\bigl(T(c)-2\pi\bigr)
 \quad(\varepsilon\ne0).
\]
The integral also defines \(P\) at \(\varepsilon=0\). The four harmonic quarter turns
give a linear map in the squared profile,
\begin{equation}\label{eq:harmonic}
 P(0,V)(X)=2\int_0^{\sqrt X}\frac{W(p)}{\sqrt{X-p^2}}\,dp
          =\int_0^X\frac{V(U)}{\sqrt{X-U}}\,dU .
\end{equation}
A constant period excess requires \(P\) proportional to \(X\).
Choose a smooth nondecreasing \(\eta\) equal to \(3X/4\) near zero and
one for \(X\ge2\), and set
\[
 \mathcal G(X)=\tfrac\pi2 X\eta(X),\qquad
 V_0(U)=\pi^{-1}\int_0^U\frac{\mathcal G'(y)}{\sqrt{U-y}}\,dy.
\]
The beta integral \(\int_y^X[(X-U)(U-y)]^{-1/2}dU=\pi\) and Fubini give
\(P(0,V_0)=\mathcal G\). For \(U>0\), \(V_0\) is smooth by \(y=Ur\) and positive
by \(\mathcal G'>0\). Near zero \(V_0(U)=\tfrac34\int_0^U y/\sqrt{U-y}\,dy=U^{3/2}\),
so \(W_0(p)=|p|V_0(p^2)=p^4\) there.
This calibration fixes the order-\(\varepsilon^2\) term in the physical
period. Higher-order terms may depend on amplitude. We correct
them by differentiating the full period map at nearby profiles.

Work in the squared-amplitude variable $X=c^2$. Fix
\(0<a_0<a<d<b\) with \(a>2\). We allow the profile to change above
the cutoff $a$ and prescribe the period on $[d,b]$. For $V=V_0+h$ use
the space of corrections and the Abel operator
\[
 \mathcal E=\{h\in C^\infty([a_0,b]):h|_{[a_0,a]}=0\},
 \qquad (\mathcal I h)(X)=\int_a^X\frac{h(U)}{\sqrt{X-U}}\,dU
 \quad(X\ge a),
\]
with \(\mathcal I h=0\) below \(a\). We extend the correction $h$ by
zero to $U<a_0$. The symbol $\|\cdot\|_k$ denotes the usual $C^k$ norm
on the compact domain in question. These norms give the interval spaces
a tame Fr\'echet grading \cite[Part~II, \S1]{Hamilton1982}. Restriction
\(R\) to \([a_0,a]\) has a Seeley extension \(S\) with
\(RS=1\), \(\|Sh\|_k\le C_k\|h\|_k\) by its absolute moment bounds
\cite{Seeley1964}. Hence \(1-SR\) splits off \(\mathcal E\).
Positivity persists near \(h=0\). Constructing \(f_0\) on \(U\ge a\)
costs one derivative, while its lower values are fixed. Extensions past
\(b\) leave \(T(c)\) unchanged for \(c\le\sqrt b\).
The beta integral gives \(\mathcal I^2 h=\pi\int_a^X h(U)dU\).
At fixed gap \(X-U\), differentiation falls on the flat extended input.
Thus \(\mathcal I\) and \(\mathcal I^{-1}=\pi^{-1}\partial_X\mathcal I\)
are tame inverses on \(\mathcal E\), of losses zero and one.

\subsection{The exact period differential}

On the two arcs with \(p\ge0\) let \(\nu_i=|p_s|\), with
\(\sigma_1=1\) on descent and \(\sigma_2=-1\) on ascent. Reflection gives
\begin{equation}\label{eq:half-speeds}
 \partial_p \nu_i=\sigma_i f-p/\nu_i,\qquad \nu_i(c,c)=0,\qquad
 T(c)=2\sum_i\int_0^c\frac{dp}{\nu_i(c,p)} .
\end{equation}
Near the turn, \(c^2-p(s)^2=s^2Q(c,s)\), \(Q(c,0)=c^2\), by Taylor's
formula. Invert the regular signed coordinate \(s\sqrt Q\) on the two
branches. Since \(p_s=-cs+O(s^2)\), for \(t=\sqrt{c^2-p^2}\) we obtain
\(\nu_i=tR_i(c,t)\) with \(R_i>0\) smooth, \(R_i(c,0)=1\). Use the
\(t\)-chart only for \(p\ge p_*>0\), with \(p_*<\sqrt{a_0}\), and
the regular coordinate \(p\) near zero.

Vary \(f\) by \(g\) at fixed \(c\). The equation
\((\delta \nu_i)_p-p\delta \nu_i/\nu_i^2=\sigma_i g\) gives
\[
 E_i(p,u)=\exp\!\left(-\int_p^u\frac{v}{\nu_i(c,v)^2}\,dv\right),\qquad
 \delta \nu_i(c,p)=-\sigma_i\int_p^c E_i(p,u)g(u)\,du.
\]
Indeed \(\delta \nu_i=O(t^2)\), whereas the homogeneous solution has
logarithmic derivative \(-1/(tR_i^2)=-1/t+O(1)\) in \(t\).
As \(0<E_i\le1\) and \((c-p)/\nu_i^2=O(1)\), differentiation of
\eqref{eq:half-speeds} and Fubini are justified, and
\begin{equation}\label{eq:period-variation}
 \delta T=2\int_0^c(K_1(c,u)-K_2(c,u))g(u)\,du,\qquad
 K_i(c,u)=\int_0^u E_i(p,u)\frac{dp}{\nu_i(c,p)^2}.
\end{equation}
Solve \((K_i)_p=(1-pK_i)/\nu_i^2\), \(K_i(c,0)=0\), up to \(p_*\).
For $p\ge p_*$ write \(K_i=1/p+tD_i\) and \(p=\sqrt{c^2-t^2}\).
Since $p_t=-t/p$, the equation for $K_i$ gives
$(K_i)_t=D_i/R_i^2$. Differentiating the decomposition itself gives
$(K_i)_t=t/p^3+D_i+t(D_i)_t$. Equating these expressions yields
\begin{equation}\label{eq:d}
 (D_i)_t=\frac{R_i^{-2}-1}{t}D_i-\frac1{p^3}.
\end{equation}
Taylor division extends the coefficient smoothly to \(t=0\).
Here the value at \(p_*\) comes from the regular initial value
problem for \(K_i\) and fixes the integration constant on each branch. The common term \(1/p\) cancels in
\(K_1-K_2\).
At \(\varepsilon=0\) the branches agree. Put
\(\widetilde D=(D_1-D_2)/\varepsilon\), extended at zero by integrating
\(\partial_\varepsilon(D_1-D_2)\) along \(\lambda\varepsilon\),
\(0\le\lambda\le1\).

For a variation \(h\in\mathcal E\) of \(V\), write
\(\delta A_0=M(p)h(p^2)\), \(M=p^{3/2}/(2\sqrt{V(p^2)})\) on $p\ge p_*$.
In \eqref{eq:period-variation} use \(g=\varepsilon(\delta A_0)'/p\)
and \(K_1-K_2=\varepsilon t\widetilde D\). Integration by parts has
zero boundary terms by flatness and \(t=0\) at the turn. At fixed
$c$ we have $t_p=-p/t$ and hence
\[
 -\partial_p(t\widetilde D/p)=
 \frac{\widetilde D+t\widetilde D_t}{t}+\frac{t\widetilde D}{p^2}.
\]
With $U=p^2$, the resulting period differential takes the form
\begin{equation}\label{eq:abel-linear}
 \begin{aligned}
 (D_VP[h])(X)&=\int_a^X k(X,\sqrt{X-U})\frac{h(U)}{\sqrt{X-U}}\,dU,\\
 k(X,t)&=\frac{X M(p)}{2p}
 \left(\widetilde D+t\widetilde D_t+t^2\widetilde D/p^2\right).
 \end{aligned}
\end{equation}
Here $p=\sqrt{X-t^2}$, and $k$ depends on $(\varepsilon,V)$. Its
square-root coordinates isolate the explicit Abel weight in
\eqref{eq:abel-linear}. At \(\varepsilon=0\), \eqref{eq:harmonic}
gives \(D_VP=\mathcal I\) for every admissible $V$. Testing against
inputs supported in $a<U<X$ and using continuity up to the boundary
therefore gives $k=1$ on the closed triangle at $\varepsilon=0$.

\subsection{Tame dependence and Volterra inversion}

Hamilton's inverse theorem requires a smooth tame inverse for the
linearized equation at every profile in a neighborhood. We first
control the dependence of $P$ and $k$ on the profile, then estimate
the inverse of \eqref{eq:abel-linear} on that whole neighborhood.

\paragraph{Dependence on the profile.}
For a regular ODE with compact parameter \(z\), consider the map
\[
 (\mathcal X,Y)\longmapsto
 (\mathcal X,Y_s-\mathcal X(s,z,Y),Y(0,z))
\]
on fixed rectangles. It is smooth tame by the calculus of composition
\cite[Part~II, \S2]{Hamilton1982}. With $\mathcal X$ fixed, the
linearized equation for a forcing $K$ and initial variation $h$ is
\[
 H(s,z)=h(z)+\int_0^s (K+CH)(\tau,z)\,d\tau,\qquad C=D_Y\mathcal X(s,z,Y).
\]
In the iterated solution rescale times by \(s\). The \(n\)-simplex
has volume \(1/n!\), and \(k\) derivatives give at most
\(C_k^n(n+1)^k\) terms and bounded factors. On bounded \(C^0\) sets,
interpolation bounds each differentiated product by
\(C_k^n(1+\|C\|_k+\|K\|_k+\|h\|_k)\) because the derivative orders sum to at
most \(k\). Summation gives a continuous tame inverse. The full
differential is triangular, with additional forcing \(\delta\mathcal X(s,z,Y)\).
Hamilton's Theorems II.3.1.1 and III.1.1.1 now give smooth tame
dependence of the regular flow. Affine time rescaling allows moving seeds.

For a transverse coordinate the map \((F,S)\mapsto(F,F(z,S(z)))\)
has second diagonal derivative \(F_s(z,S(z))\) acting by multiplication,
with smooth tame reciprocal when bounded away from zero. This covers
the crossing times, the turn coordinate and the regular momentum chart.
Taylor division costs one derivative per division. Applying these facts
to \(R_i,K_i,D_i\) on their respective charts and integrating in
\(\lambda\) for \(\widetilde D\) proves that \(P\) and \(k\) are smooth
tame.
For \(P\) one evaluates the nonsingular time integral up to the
transverse return sections. For \(k\) one integrates \eqref{eq:d}
from \(t=\sqrt{c^2-p_*^2}\) to the turn. A finite cover of the
sampled orbits supplies compact domains with margins for these
coordinate changes. Compactness and continuity allow a single finite-seminorm
neighborhood of \((0,V_0)\) with \(|f|\le1\), uniform coordinate bounds,
and \(k_0(X):=k(X,0)>1/2\) throughout \([a,b]\).

\paragraph{The Volterra equation.}
To apply \(\mathcal I^{-1}\) to \eqref{eq:abel-linear}, put \(t=\sqrt{X-U}\) and
\[
 H(X,t)=\pi^{-1}\int_0^1
  k(X-(1-v)t^2,\sqrt v\,t)\frac{dv}{\sqrt{v(1-v)}} .
\]
Fubini with intermediate variable \(U+v(X-U)\) gives
\(\pi^{-1}\mathcal I D_VP[h]=\int_a^X H(X,t)h(U)\,dU\).
All coefficient derivatives pass under the integrable beta weight, and
\(H(X,0)=k_0(X)\).
In differentiating the resulting integral at fixed \(U\), the boundary
term is exactly multiplication by \(k_0\). The derivative of
\(\sqrt{X-U}\) accounts for the one remaining integrable singularity. Consequently
\[
 \mathcal I^{-1}D_VP[h]=k_0h+
  \int_a^X\bigl(H_X(X,t)+H_t(X,t)/(2t)\bigr)h(U)\,dU .
\]
To differentiate at fixed gaps, compute \(k,H\) also for
\(a-\gamma\le U\le X\le b\), taking \(a-\gamma>p_*^2\).
For \(X\in[a,b]\), cut off the smooth coefficients in
\(t/\sqrt{X-a+\gamma}\) by a function equal to one up to
\(\sqrt{(b-a)/(b-a+\gamma)}\) and zero near one. The cutoff is independent of the profile and preserves the kernel
for $a\le U\le X\le b$.

Extend by zero in $t$ and use Seeley extension across $X=a$.
The extended coefficients are now defined on fixed rectangles.
In an iterated integral, once an intermediate argument falls below
$a$, the terminal value of the data is zero. We can therefore
differentiate at fixed gaps throughout the integral. This applies
also to kernels with odd Taylor coefficients in $t$.

Divide by \(k_0\) to obtain \(1+\mathcal V\), with kernel
\(A_1(X,\sqrt r)+r^{-1/2}A_2(X,\sqrt r)\), \(r=X-U\). Write
\(A=(A_1,A_2)\), \(l=b-a\). On bounded \(\|A\|_0\) sets the kernel is
bounded by \(C r^{-1/2}\), so integration over \(r_i\ge0\),
\(\sum r_i\le l\), gives
\[
 \|\mathcal V^n\|_{0\to0}\le
 \frac{(C\Gamma(1/2)\sqrt l)^n}{\Gamma(1+n/2)} .
\]
To see where the $X$-derivatives fall, denote this kernel by
$\kappa(X,r)$ and put $S_0=0$, $S_j=r_1+\cdots+r_j$. With the flat
zero extension of $g$, the $n$th iterate is
\[
 (\mathcal V^ng)(X)=
 \int_{\substack{r_j\ge0\\ S_n\le l}}
 \left(\prod_{j=1}^n\kappa(X-S_{j-1},r_j)\right)
 g(X-S_n)\,dr_1\cdots dr_n .
\]
The domain and the weights $r_j^{-1/2}$ are fixed as $X$ varies.
Derivatives act on the smooth coefficients and on $g$. For
\(g\ne0\) normalize by \(\|g\|_0\).
In each differentiated product the orders on the \(n+1\) factors
sum to at most \(k\). Interpolating each between orders zero and \(k\)
bounds their product by
\(C_k^{n+1}(1+\|A\|_k+\|g\|_k/\|g\|_0)\), since the exponents of the
high norms sum to at most one. Thus the differentiated Neumann series
has the same summable gamma bound with an extra factor
\(C_k^{n+1}(n+1)^k\), and its sum satisfies
\[
 \|(1+\mathcal V)^{-1}g\|_k\le C_k
 \bigl(\|g\|_k+(1+\|A\|_k)\|g\|_0\bigr).
\]
The sum is flat at \(a\), unique in \(C^0\), and jointly continuous by
local uniform convergence in each norm. The estimate is jointly tame
on locally bounded \(\|g\|_0\) sets. Composing with the smooth tame
coefficient maps and division by \(k_0\) costs a fixed number of
derivatives independent of \(k\). Hamilton's inverse-family theorem
\cite[II.3.1.1]{Hamilton1982} makes the inverse of
\(\mathcal I^{-1}D_VP\) smooth tame throughout the neighborhood.

\subsection{Exact prescription}

Put \(Q(\varepsilon,h)=\mathcal I^{-1}
 [P(\varepsilon,V_0+h)-P(\varepsilon,V_0)]\).
The difference vanishes on \([a_0,a]\) since each orbit samples only
\(|p|\le c\). Thus \((\varepsilon,h)\mapsto(\varepsilon,Q)\) is smooth
tame between open subsets of \(\mathbb R\times\mathcal E\). Its full
differential has smooth tame inverse
\[
 (e,j)\longmapsto\bigl(e,(D_hQ)^{-1}(j-e\partial_\varepsilon Q)\bigr).
\]
Hamilton's local inverse theorem \cite[III.1.1.1]{Hamilton1982}
therefore supplies a smooth tame inverse near \((0,0)\). Choose a smooth
\(\chi\) vanishing near and below \(a\) and equal to one on \([d,b]\).
The target
\[
 \left(\varepsilon,\mathcal I^{-1}
 [\chi(X)(\pi X/2-P(\varepsilon,V_0)(X))]\right)
\]
passes through the origin since \(P(0,V_0)=\pi X/2\) on its cutoff
support. For sufficiently small \(\varepsilon\ne0\) its preimage gives
\(P(\varepsilon,V)=\pi X/2\) on \([d,b]\), hence
\(T(c)=T_*=2\pi+\pi\varepsilon^2\) and \(f'(0)=3\varepsilon\).
Choose \(J\Subset(\sqrt d,\sqrt b)\) and extend \(f\) smoothly and oddly
outside the sampled range. Smooth dependence on \(\varepsilon\) gives
the smallness asserted in Lemma~\ref{lem:plateau}.\qed

\begin{proof}[Proof of Theorem~\ref{thm:main}]
Use Lemma~\ref{lem:plateau} and take $a(x^1)=a_*+\delta\cos x^1$ with
$\delta>0$ and $[a_*-\delta,a_*+\delta]\subset J$.
Section~\ref{sec:geometry} gives regularity and nonreversibility.
The contraction of \eqref{eq:torus-berwald} with $\rho\ell$ gives
$L=0$. At $x^1=\pi/2$ we have $a'=-\delta$. Choosing a zero crossing
of $p$ in this fibre gives $B_{(x,u)}(w,w,w)=\delta f'(0)w\ne0$.
\end{proof}

\section*{Acknowledgement}
The authors gratefully acknowledge the support of the Fundamental and Interdisciplinary
Disciplines Breakthrough Plan of the Ministry of Education of China (JYB2025XDXM112).

\section*{Use of generative AI}
OpenAI's ChatGPT assisted in exploring the construction, checking
intermediate calculations, and drafting the mathematical exposition.

\bigskip
\noindent\textsc{Zhuoqi Li}\\
Dongguan Middle School Songshan Lake School, Dongguan, Guangdong, China\\
\textit{E-mail address:} \href{mailto:429774494@qq.com}{429774494@qq.com}

\medskip
\noindent\textsc{Jianyu Mao}\\
School of Mathematical Sciences, Shanghai Key Laboratory of PMMP, East China Normal University, Shanghai 200241, China\\
\textit{E-mail address:} \href{mailto:1430658938@qq.com}{1430658938@qq.com}

\medskip
\noindent\textsc{Linfeng Zhou}\\
School of Mathematical Sciences, Shanghai Key Laboratory of PMMP, East China Normal University, Shanghai 200241, China\\
\textit{E-mail address:} \href{mailto:lfzhou@math.ecnu.edu.cn}{lfzhou@math.ecnu.edu.cn}

\end{document}